\documentclass[11pt,a4paper]{article}
\usepackage{amsmath,amssymb,amsthm}
\usepackage[margin=30mm]{geometry}
\usepackage[linktocpage=true]{hyperref}
\usepackage{cleveref}   
\usepackage[pagewise, mathlines]{lineno} 
\usepackage{tikz}
\usetikzlibrary{decorations.pathreplacing}

\theoremstyle{plain}
\newtheorem{thm}{Theorem}[section]
\newtheorem{prop}[thm]{Proposition}
\newtheorem{lem}[thm]{Lemma}
\newtheorem{cor}[thm]{Corollary}
\theoremstyle{definition}
\newtheorem{dfn}[thm]{Definition}
\newtheorem{rem}[thm]{Remark}
\newtheorem{eg}[thm]{Example}

\theoremstyle{plain}
\newtheorem{thmA}{Theorem}

\numberwithin{equation}{section}

\newcommand{\bb}[1]{\mathbb{#1}}
\newcommand{\mca}[1]{\mathcal{#1}}
\newcommand{\R}{\bb{R}}
\newcommand{\Z}{\bb{Z}}
\newcommand{\Q}{\bb{Q}}
\newcommand{\C}{\bb{C}}

\newcommand{\ol}{\overline}
\newcommand{\wt}{\widetilde}
\newcommand{\internal}[1]{\par\medskip\noindent
\fbox{\parbox{0.95\linewidth}{\small\textbf{Internal note, not for the
published version.}\\ #1}}\par\medskip}
\renewcommand{\internal}[1]{}  
\DeclareMathOperator{\Gal}{Gal}
\DeclareMathOperator{\Ind}{Ind}
\DeclareMathOperator{\lk}{lk}
\DeclareMathOperator{\fix}{fix}
\DeclareMathOperator{\orb}{orb}

\title{\bfseries Chebotarev links are stably Chebotarev}
\author{\Large Nadav Gropper \and \Large Jun Ueki \and \Large Yi Wang}
\date{}

\begin{document}
\maketitle
{\renewcommand{\thefootnote}{}%

\begin{abstract}
A sequence of knots that obeys the Chebotarev law in the sense of Mazur and McMullen is an analogue of the set of the prime ideals of a number field.
We prove that the law passes to the preimage of the sequence under every finite cover branched along a finite sublink, when the components of the preimage are ordered by the norm, as the prime ideals are.
Thus every Chebotarev link is stably Chebotarev, a property assumed in the analogue of the Neukirch--Uchida theorem for 3-manifolds due to the authors.
The same holds for compact Lie groups.
The proof rests on a count of the components of degree one.
More generally, the Chebotarev law holds for the orderings induced by suitable length functions, such as the period of the closed orbits of a flow, and a growth condition on the length function is necessary for the covers of degree two.
As a consequence, we recover the theorem that a Chebotarev link is stably generic.
\end{abstract}

\tableofcontents

\section{Introduction}

\subsection{The main result} \label{subsec.law}

In arithmetic topology, a knot in a 3-manifold is regarded as an analogue of a prime ideal of a number field; see Morishita \cite{Morishita2024}.
The following law is an analogue of the Chebotarev density theorem.
Let $M$ be an oriented connected closed 3-manifold, and let $(K_i)_{i\in \Z_{\geq 1}}$ be a sequence of mutually disjoint oriented knots in $M$.
Put $\mca{K}=\bigcup_i K_i$ and $L_n=\bigcup_{i\leq n}K_i$, and for $j>n$, let $[K_j]$ denote the conjugacy class of $K_j$ in $\pi_1(M-L_n)$.

\begin{dfn}[{\cite{Mazur2025Po, McMullen2013CM}}] \label{dfn.Chebotarev}
The sequence $(K_i)_i$ is said to \emph{obey the Chebotarev law} if the equality
\[\lim_{\nu\to\infty}\frac{\#\{n<j\leq \nu\mid \rho([K_j])=C\}}{\nu}
=\frac{\#C}{\#G}\]
holds for every $n\in \Z_{\geq 1}$, every finite group $G$, every surjective homomorphism $\rho\colon \pi_1(M-L_n)\to G$, and every conjugacy class $C\subset G$.
An infinite link is called a \emph{Chebotarev link} if it is the union of a sequence obeying the Chebotarev law.
\end{dfn}

The Chebotarev law depends on the ordering of the knots, since the limit is a density with respect to the enumeration.
Mazur \cite{Mazur2025Po} asked whether $S^{3}$ admits such a sequence, and McMullen \cite{McMullen2013CM} proved that the closed orbits of a topologically mixing pseudo-Anosov flow on a closed 3-manifold, ordered by length, obey the law.
The unramified case of the Chebotarev law, in which the homomorphism is defined on the fundamental group of the manifold itself,
was treated by Parry and Pollicott \cite{ParryPollicott1986ETDS} for Axiom A flows and by Adachi and Sunada \cite[Proposition C]{AdachiSunada1987JFA} for a topologically mixing Anosov flow on a compact manifold;
see also Sunada \cite[Proposition II-2-12]{Sunada1984ASPM}.

The Chebotarev law is a condition on one sequence of knots in one manifold, whereas the Chebotarev density theorem holds in every number field.
We prove that the law passes to every finite branched cover, when the knots in the cover are ordered in the way in which the prime ideals of an extension are ordered by the norm $\mathrm{N}(\mathfrak{P})=\mathrm{N}(\mathfrak{p})^{f}$.

Let $h\colon N\to M$ be a finite cover branched along a finite sublink of $\mca{K}$.
Every component $K'$ of $h^{-1}(\mca{K})$ lies over a unique $K_i$; it has a degree $k$, which is the degree of the covering $K'\to K_i$, and a norm $\mathrm{N}(K')=i^{k}$.
A norm ordering is an ordering of the components of $h^{-1}(\mca{K})$ by increasing norm, with an arbitrary order among the components of equal norm (\Cref{dfn.norm}).

\begin{thmA}[\Cref{thm.compatible} and \Cref{prop.norm.compatible}] \label{thmA.stable}
Let $(K_i)_i$ obey the Chebotarev law in $M$, and let $h\colon N\to M$ be a finite cover branched along a finite sublink of $\mca{K}$.
Then every norm ordering of the components of $h^{-1}(\mca{K})$ obeys the Chebotarev law in $N$.
\end{thmA}

The sequence $(K_i)_i$ is said to be stably Chebotarev if the conclusion of \Cref{thmA.stable} holds for every finite cover $h$ branched along a finite sublink of $\mca{K}$ (\Cref{dfn.stably}).
Thus every sequence obeying the Chebotarev law is stably Chebotarev (\Cref{cor.stably}).
The same holds for the variant of this notion in \cite{GropperUekiWang-NU}, in which the norm is $p_i^{k}$ for the $i$-th prime number $p_i$, and for the variant in \cite{Ueki7} (\Cref{rem.removal}).

\subsection{Chebotarev links in arithmetic topology} \label{subsec.background}

An infinite link plays the role of the set of the prime ideals of a number field in two theories for 3-manifolds, and each theory imposes a condition on the link.

The first theory is the idelic class field theory for 3-manifolds.
Niibo and Ueki \cite{NiiboUeki2019TAMS}, following Niibo \cite{Niibo2014}, established analogues of the global reciprocity law and of the existence theorem for a link $\mca{K}$ in $M$ that is \emph{very admissible}, that is, such that the components of $h^{-1}(\mca{K})$ generate $H_1(N)$ for every finite cover $h\colon N\to M$ branched along a finite sublink of $\mca{K}$; see also \cite[Chapter 7]{Morishita2024}.
In that setting, Tashiro \cite{Tashiro2025RMS} proved an analogue of the Hasse norm principle.
Mihara \cite{Mihara2019Canada} gave a cohomological formulation of the theory, which includes analogues of the ray class groups, for a link that is \emph{stably generic}, that is, such that the components of $h^{-1}(\mca{K})-L'$ generate $H_1(N-L')$ for every such cover $h$ and every finite sublink $L'$ of $h^{-1}(\mca{K})$.
A stably generic link is very admissible by the definitions, whereas it is a theorem that every Chebotarev link is stably generic \cite[Theorem 3]{Ueki7}.
That theorem supplies links of geometric origin to which the theory applies, such as the planetary links \cite[Corollary 1.3]{McMullen2013CM} (see also \cite{Ueki_planetaryCheb}) and the link of the modular knots and the trefoil \cite[Theorem B]{Ueki_MKC1}.

The second theory is the analogue of the Neukirch--Uchida theorem, by which a number field is determined by its absolute Galois group \cite[Chapter XII]{NSW}.
That analogue is proved in \cite{GropperUekiWang-NU} for the covers of $S^{3}$ branched along finite sublinks of a stably Chebotarev link, where the norm is defined by the prime number $p_i$ in place of the index $i$; see Definition 2.11 and Section 4 of that article.
By \Cref{thm.lambda} and \Cref{eg.length} \textup{(2)}, the union of every sequence obeying the Chebotarev law in $S^{3}$ is a stably Chebotarev link in that sense.

For a sequence $(K_i)_i$ and its union $\mca{K}$, the conditions are therefore related as follows:
\begin{align*}
(K_i)_i\ \text{is stably Chebotarev}&\iff (K_i)_i\ \text{obeys the Chebotarev law}\\
&\implies \mca{K}\ \text{is stably generic}\implies \mca{K}\ \text{is very admissible}.
\end{align*}
Hence the law of \Cref{dfn.Chebotarev} alone makes the results of both theories available.
\Cref{thmA.stable} also yields another proof that the union of a sequence obeying the Chebotarev law is stably generic (\Cref{cor.generic}).

\subsection{Other orderings} \label{subsec.results}

\Cref{thmA.stable} holds for many other orderings of the components.
A length function $\lambda$ assigns a real number $\lambda(K_i)\geq 0$ to every knot $K_i$ so that $\lambda(K_i)$ is a non-decreasing function of $i$ that tends to infinity, and the induced length of a component of degree $k$ over $K_i$ is $k\,\lambda(K_i)$ (\Cref{dfn.lambda}); the norm orderings are the orderings by the induced length for $\lambda(K_i)=\log i$.
Let $\pi_\lambda(T)$ denote the number of the knots of length at most $T$.
If $\lambda$ satisfies the growth condition $\pi_\lambda(T/2)=o(\pi_\lambda(T))$ and a condition on the number of the knots of equal length, then every ordering by the induced length obeys the Chebotarev law in $N$, and the natural density of a set of components is the same for all these orderings (\Cref{thm.lambda}).
The two conditions hold for $\lambda(K_i)=\log p_i$, which defines the norm of \cite{GropperUekiWang-NU}, and for the periods of the closed orbits of a flow whose number of closed orbits of period at most $T$ is asymptotic to $e^{\delta T}/(\delta T)$ for some $\delta>0$.
In the latter case, the closed orbits of the lifted flow, ordered by the period, obey the Chebotarev law, and the proof uses no property of the lifted flow (\Cref{cor.flow}).
For a tower $N'\to N\to M$ of finite branched covers, the theorem applies to $N'$ in two ways, and both ways define the same natural densities (\Cref{cor.tower}).

For the covers of degree two, the growth condition is also necessary: if $h$ has degree two and some ordering by the induced length obeys the Chebotarev law in $N$, then $\lambda$ satisfies the growth condition (\Cref{thm.necessity}).
For example, if $h$ has degree two, then the orderings in which every component takes the position of its image are the orderings induced by the length function $\lambda(K_i)=3^{i}$, which does not satisfy the growth condition.
The Chebotarev law can fail for these orderings, for the reason familiar from number fields: if the prime ideals of $\Q(\sqrt5)$ are ordered by the rational prime below them, then the inert primes have a positive density, and the Frobenius classes in $\Q(\zeta_5)/\Q(\sqrt5)$ have the densities $\frac13$ and $\frac23$.
The same densities occur for the double cover of $S^{3}$ branched along $K_1$ (\Cref{eg.running}).

These results answer the three parts \textup{(1)}, \textup{(2)} \textup{(i)}, and \textup{(2)} \textup{(ii)} of \cite[Question 16]{Ueki7}.
Every sequence obeying the Chebotarev law is stably Chebotarev, as asked in part \textup{(1)}.
The law can fail for the ordering of part \textup{(2)} \textup{(i)}, in which every component takes the position of its image (\Cref{sec.naive}), and it holds for the ordering by length of part \textup{(2)} \textup{(ii)} if the knots are the closed orbits of a flow as above (\Cref{cor.flow}).

\subsection{Compact Lie groups} \label{subsec.compact.intro}

The Chebotarev law has a version for a compact Lie group $G$ whose identity component is semisimple, in which $\rho$ has dense image and the Frobenius classes are equidistributed with respect to the Haar measure; the modular knots obey it for the orderings by generic length functions \cite[Theorem 8.1 (2)]{Ueki_MKC1} and for the ordering by the trace \cite[Theorem A (1)]{Ueki_MKC2}, and for $G=\mathrm{SU}(2)$ it is an analogue of the Sato--Tate law.
That version is stable as well.

\begin{thmA}[\Cref{thm.compact} and \Cref{prop.norm.compatible}] \label{thmA.compact}
Let $(K_i)_i$ obey the Chebotarev law for compact groups in $M$, in the sense of \Cref{dfn.compact}, and let $h\colon N\to M$ be a finite cover branched along a finite sublink of $\mca{K}$.
Then every norm ordering of the components of $h^{-1}(\mca{K})$ obeys the Chebotarev law for compact groups in $N$.
\end{thmA}

The same holds for all the orderings of \Cref{thm.lambda}; see \Cref{thm.compact}.

\subsection{Outline of the proof and organization} \label{subsec.method}

The theorems are consequences of one observation, \Cref{prop.degree.one}: the components of degree one of $h^{-1}(\mca{K})$ over $K_1,\dots,K_j$ are asymptotic to $j$ in number, that is, they are one per knot on average, and the Chebotarev law holds for them when they are counted by the index of their images.
In a number field, the corresponding fact is that the prime ideals of degree one are one over each prime number on average.
The proofs use no property of the sequence $(K_i)_i$ other than the Chebotarev law; in particular, no flow is involved.

\Cref{sec.cover} fixes the definitions and recalls the correspondence between the components of the preimage of a knot and the orbits of the monodromy (\Cref{lem.orbits}), and \Cref{sec.degree.one} deduces \Cref{prop.degree.one} from the law in $M$ and from a count of fixed points in a finite group, which is Burnside's lemma in its simplest case.
A norm ordering differs from the count of \Cref{prop.degree.one} by a negligible number of components: the components of degree one appear in the order of their images, and if a component of degree at least two has norm at most $X$, then it lies over one of the first $X^{1/2}$ knots.
In \Cref{sec.compatible}, an ordering with these two properties, in an asymptotic form, is said to be compatible; we prove that the compatible orderings obey the Chebotarev law (\Cref{thm.compatible}) and that they include the norm orderings (\Cref{prop.norm.compatible}) and the orderings induced by a length function satisfying two conditions (\Cref{thm.lambda}).
\Cref{sec.towers}, \Cref{sec.compact}, and \Cref{sec.naive} concern towers of covers, the Chebotarev law for compact groups, and the orderings in which every component takes the position of its image, respectively.

\section{Knots in a finite branched cover} \label{sec.cover}

\subsection{Setting and conventions} \label{subsec.setting}

Throughout this article, $M$, $(K_i)_i$, $\mca{K}$, and $L_n$ are as in \Cref{subsec.law}, and $h\colon N\to M$ is a finite cover branched along a finite sublink $L\subset \mca{K}$.
Thus $N$ is an oriented connected closed 3-manifold, the map $h$ restricts to a finite cover $N-h^{-1}(L)\to M-L$, and the preimage of every knot $K_i$ is a finite disjoint union of knots, which we orient so that $h$ preserves the orientations.
More precisely, $N$ is the completion of a connected finite cover of $M-L$ in the sense of Fox \cite{Fox1957}; the cover $h$ is not assumed to be Galois, and it may be unbranched along some components of $L$.
Let $\deg h$ denote the number of sheets of the cover $N-h^{-1}(L)\to M-L$.
Every component $K'$ of $h^{-1}(\mca{K})$ lies over a unique $K_i$, the restriction $K'\to K_i$ of $h$ is a covering of circles, and at most $\deg h$ components lie over one knot.

\begin{dfn} \label{dfn.norm}
Let $K'$ be a component of $h^{-1}(\mca{K})$, and let $K_i$ denote the knot over which $K'$ lies.
The \emph{degree} of $K'$ is defined to be the degree $k$ of the covering $K'\to K_i$, and the \emph{norm} of $K'$ is defined to be $\mathrm{N}(K')=i^{k}$.
An \emph{ordering} of the components of $h^{-1}(\mca{K})$ means a sequence $(K'_\nu)_{\nu\in \Z_{\geq 1}}$ in which every component appears exactly once.
An ordering $(K'_\nu)_\nu$ is called a \emph{norm ordering} if $\mathrm{N}(K'_\nu)\leq \mathrm{N}(K'_{\nu'})$ holds for all $\nu<\nu'$.
\end{dfn}

Thus a norm ordering is an ordering by increasing norm, with an arbitrary order among the components of equal norm.
The letters $i$ and $j$ always index the knots of the sequence $(K_i)_i$, the letters $\nu$ and $\nu'$ denote positions in a sequence, mostly in an ordering of the components of $h^{-1}(\mca{K})$, and $k$ denotes a degree.
For an oriented knot $K$ in a connected manifold $W$, let $[K]\subset \pi_1(W)$ denote the conjugacy class that corresponds to the free homotopy class of $K$.

We use the Chebotarev law in the following equivalent form.
The sequence $(K_i)_i$ obeys the Chebotarev law if and only if, for $n$, $G$, and $\rho$ as in \Cref{dfn.Chebotarev} and for every class function $\varphi\colon G\to \C$, we have
\begin{equation} \label{eq.law.class}
\lim_{\nu\to\infty}\frac1\nu\sum_{n<j\leq \nu}\varphi\bigl(\rho([K_j])\bigr)=\frac1{\#G}\sum_{g\in G}\varphi(g),
\end{equation}
where $\varphi(\rho([K_j]))$ denotes the value of $\varphi$ on the conjugacy class $\rho([K_j])$.
Indeed, the equality of \Cref{dfn.Chebotarev} is the case of the indicator function of $C$, and every class function is a linear combination of such indicator functions.

\subsection{Components and orbits of the monodromy} \label{subsec.monodromy}

Let $m\in \Z_{\geq 1}$ be such that $L\subset L_m$ holds, and put $Y=N-h^{-1}(L_m)$.
The restriction $Y\to M-L_m$ of $h$ is a finite cover with $\deg h$ sheets.
We fix a base point $b_N\in Y$, put $b_M=h(b_N)$ and $\Pi=\pi_1(M-L_m,b_M)$, and regard $H=\pi_1(Y,b_N)$ as a subgroup of index $\deg h$ of $\Pi$ by means of the injection induced by $h$.
For $s\in \Pi$, let $b_N\cdot s$ denote the endpoint of the lift of a loop representing $s$ that starts at $b_N$.
Let $H\backslash \Pi$ denote the set of the right cosets $Hs$ with $s\in \Pi$.
The map $Hs\mapsto b_N\cdot s$ is a bijection from $H\backslash \Pi$ to the fiber $h^{-1}(b_M)$, and the right multiplication by $\gamma\in \Pi$ on $H\backslash\Pi$ corresponds to the map that sends a point of the fiber to the endpoint of the lift of $\gamma$ starting at that point.

\begin{lem} \label{lem.orbits}
Let $i>m$, and let $\gamma\in \Pi$ be an element of the class $[K_i]$.
\begin{enumerate}
\item The components of $h^{-1}(K_i)$ correspond bijectively to the orbits of the right multiplication by $\gamma$ on $H\backslash \Pi$, and a component of degree $k$ corresponds to an orbit with $k$ elements.
\item If a coset $Hs$ with $s\in \Pi$ belongs to an orbit with $k$ elements, then $s\gamma^{k}s^{-1}$ belongs to $H$, and its conjugacy class in $H=\pi_1(Y)$ is the class $[K']$ of the component $K'$ that corresponds to the orbit.
\end{enumerate}
In particular the components of degree one of $h^{-1}(K_i)$ correspond to the fixed points $Hs$ of $\gamma$, and if $K'$ corresponds to $Hs$, then $[K']$ is the conjugacy class of $s\gamma s^{-1}$ in $H$.
\end{lem}

\begin{proof}
There is a path $c$ in $M-L_m$ from $b_M$ to a point $x\in K_i$ such that $\gamma$ is the class of the loop that runs along $c$, once along $K_i$, and back along $c$.
The lifts of $c$ define a bijection from $h^{-1}(b_M)$ to $h^{-1}(x)$.
Under this bijection, the action of $\gamma$ corresponds to the map $\tau\colon h^{-1}(x)\to h^{-1}(x)$ that sends a point to the endpoint of the lift of $K_i$ starting at that point.
The orbits of $\tau$ are the sets $K'\cap h^{-1}(x)$, where $K'$ runs over the components of $h^{-1}(K_i)$, and the set $K'\cap h^{-1}(x)$ has as many elements as the degree of $K'$.
This proves \textup{(1)}.
In the situation of \textup{(2)}, the lift of a loop representing $s\gamma^{k}s^{-1}$ that starts at $b_N$ runs to the point $b_N\cdot s$, then along the lift of $\gamma^{k}$ starting at $b_N\cdot s$, and back.
The lift of $\gamma^{k}$ starting at $b_N\cdot s$ is a closed loop, and it is homotopic with fixed endpoints to the loop that runs along the lift of $c$ starting at $b_N\cdot s$, once along the corresponding component $K'$, and back.
Hence the lift of $s\gamma^{k}s^{-1}$ is a closed loop, and it is freely homotopic to $K'$ in $Y$.
\end{proof}

For the assertion \textup{(1)} and for the case $k=1$ of \textup{(2)}, compare \cite[Proposition 20 and Lemma 5]{Ueki7}.
We use \Cref{lem.orbits} through finite quotients, in the following form.

\begin{cor} \label{cor.orbits.finite}
Let $\mca{N}$ be a normal subgroup of finite index of $\Pi$ that is contained in $H$, put $Q=\Pi/\mca{N}$ and $\ol{H}=H/\mca{N}$, let $i>m$, and let $q\in Q$ be an element of the image of the class $[K_i]$.
\begin{enumerate}
\item The components of $h^{-1}(K_i)$ correspond bijectively to the orbits of the right multiplication by $q$ on $\ol{H}\backslash Q$, and a component of degree $k$ corresponds to an orbit with $k$ elements.
\item If a coset $\ol{H}s$ with $s\in Q$ belongs to an orbit with $k$ elements, then $sq^{k}s^{-1}$ belongs to $\ol{H}$, and it is the image of an element of the class $[K']\subset H$ of the component $K'$ that corresponds to the orbit.
\end{enumerate}
\end{cor}

\begin{proof}
The sets $H\backslash \Pi$ and $\ol{H}\backslash Q$ coincide as sets with a right action of $\Pi$, so that the assertions follow from \Cref{lem.orbits}.
\end{proof}

The following example, which is used throughout the article, shows that the Chebotarev law in $N$ can fail if the ordering does not take the degrees of the components into account.

\begin{eg} \label{eg.running}
Let $(K_i)_i$ obey the Chebotarev law in $S^{3}$, and let $h\colon N\to S^{3}$ be the double cover branched along $K_1$.
The group $\pi_1(N-h^{-1}(K_1))$ is the subgroup of $\pi_1(S^{3}-K_1)$ of the loops whose linking number with $K_1$ is even, and we let $\rho\colon \pi_1(N-h^{-1}(K_1))\to \Z/2\Z$ send such a loop to the residue modulo $2$ of half of that linking number.
For $i\geq 2$, the components of $h^{-1}(K_i)$ and their classes are determined by the residue of $\lk(K_i,K_1)$ modulo $4$ as follows, and each of the four residues has the density $\frac14$ by the Chebotarev law for the surjection $\pi_1(S^{3}-K_1)\to \Z/4\Z$ defined by the linking number with $K_1$.
\begin{center}
\begin{tabular}{c|c|c|c|c}
$\lk(K_i,K_1)\bmod 4$ & components over $K_i$ & degree & norm & $\rho([K'])$\\ \hline
$0$ & two & $1$ & $i$ & trivial\\
$2$ & two & $1$ & $i$ & nontrivial\\
$1$ or $3$ & one & $2$ & $i^{2}$ & nontrivial
\end{tabular}
\end{center}
\Cref{fig.double} shows the two kinds of preimages.
Among the components over $K_2,\dots,K_j$, which are $3j/2+o(j)$ in number, the trivial class occurs $j/2+o(j)$ times.
Hence, if every component takes the position of its image, then the two classes have the densities $\frac13$ and $\frac23$, and the Chebotarev law fails.
In a norm ordering, the components of degree two have density zero, because at most $X^{1/2}$ of them have norm at most $X$, and the two classes have the density $\frac12$ each.
In the notation of \Cref{cor.orbits.finite}, we have $m=1$, $Q=\Z/4\Z$ through the linking number with $K_1$ modulo $4$, and $\ol{H}=2\Z/4\Z$.
The set $\ol{H}\backslash Q$ has two elements, and $q\in Q$ fixes both of them if $q$ is even and exchanges them if $q$ is odd.
The groups $Q$ and $\ol{H}$ are isomorphic to $\Gal(\Q(\zeta_5)/\Q)$ and $\Gal(\Q(\zeta_5)/\Q(\sqrt5))$, and the densities $\frac13$ and $\frac23$ above are those of the example of number fields in \Cref{subsec.results}.
\end{eg}

\begin{figure}[ht]
\centering
\begin{tikzpicture}[x=1cm,y=1cm]
\begin{scope}
\draw (0,0.4) ellipse [x radius=1.2, y radius=0.32];
\draw (0,-0.4) ellipse [x radius=1.2, y radius=0.32];
\draw[->] (1.5,0) -- (2.2,0) node[midway,above] {\small $h$};
\draw (3.7,0) ellipse [x radius=1.2, y radius=0.32];
\node[right] at (4.95,0) {\small $K_i$};
\node[below,align=center] at (1.85,-0.95) {\small $\lk(K_i,K_1)$ even:\\ \small two components of degree $1$ and norm $i$};
\end{scope}
\begin{scope}[xshift=7.4cm]
\draw[domain=0:720,samples=361,smooth,variable=\t] plot ({1.2*cos(\t)},{0.4*sin(\t/2-135)/sqrt(sin(\t/2-135)^2+0.03)+0.32*sin(\t)});
\draw[preaction={draw,white,line width=2pt},domain=262:294,samples=33,smooth,variable=\t] plot ({1.2*cos(\t)},{0.4*sin(\t/2-135)/sqrt(sin(\t/2-135)^2+0.03)+0.32*sin(\t)});
\draw[preaction={draw,white,line width=2pt},domain=606:638,samples=33,smooth,variable=\t] plot ({1.2*cos(\t)},{0.4*sin(\t/2-135)/sqrt(sin(\t/2-135)^2+0.03)+0.32*sin(\t)});
\draw[->] (1.5,0) -- (2.2,0) node[midway,above] {\small $h$};
\draw (3.7,0) ellipse [x radius=1.2, y radius=0.32];
\node[right] at (4.95,0) {\small $K_i$};
\node[below,align=center] at (1.85,-0.95) {\small $\lk(K_i,K_1)$ odd:\\ \small one component of degree $2$ and norm $i^{2}$};
\end{scope}
\end{tikzpicture}
\caption{The preimage of a knot $K_i$ with $i\geq 2$ in the double cover of \Cref{eg.running}, drawn as a covering of circles.}
\label{fig.double}
\end{figure}
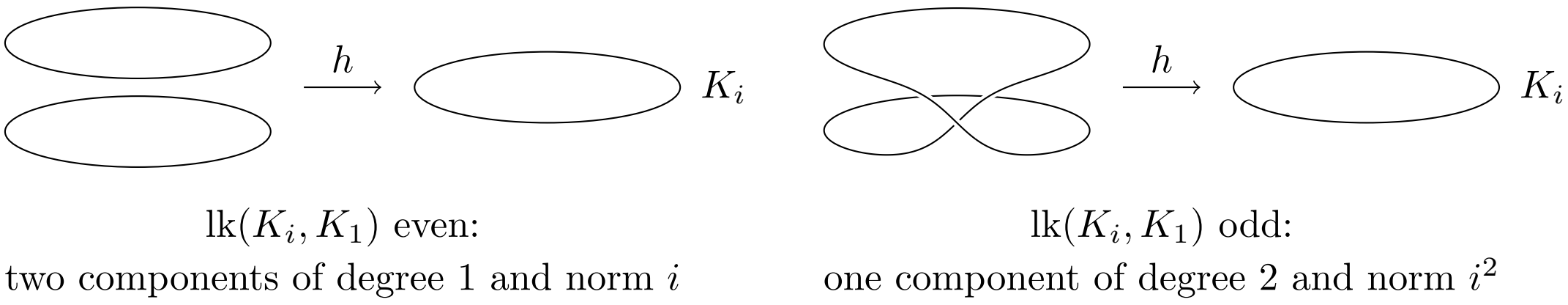

\section{Components of degree one} \label{sec.degree.one}

In a number field $F$, the prime ideals of degree one over $\Q$ are one over each prime number on average, and they have density one among all prime ideals of $F$ ordered by the norm.
This section establishes the counterpart of the first fact for knots (\Cref{prop.degree.one}); the counterpart of the second fact is the condition \textup{(C2)} of \Cref{sec.compatible}, which holds for the norm orderings by \Cref{prop.norm.compatible}.
For a link that is stably Chebotarev in the sense of \cite{GropperUekiWang-NU}, the counterpart of the second fact for the Dirichlet density is Lemma 5.3 of that article.
The present article concerns the natural density of \Cref{dfn.Chebotarev}; compare \cite[Proposition 4.9]{GropperUekiWang-NU} for the passage from the natural density to the Dirichlet density.

Let $\mca{D}$ denote the set of the components of degree one of $h^{-1}(\mca{K})$, and for $j\in \Z_{\geq 0}$, let $\mca{D}(j)\subset \mca{D}$ denote the subset of the components that lie over $K_1,\dots,K_j$.
Thus $\mca{D}(j)-\mca{D}(m)$ is the set of the components of degree one over $K_{m+1},\dots,K_j$ for $m\leq j$.
The proof of \Cref{prop.degree.one} reduces to the following count in a finite group.

\begin{lem} \label{lem.count}
Let $Q$ be a finite group, let $\ol{H}\subset Q$ be a subgroup, let $\ol{\rho}\colon \ol{H}\to G$ be a surjective homomorphism onto a group $G$, and let $C\subset G$ be a conjugacy class.
For $q\in Q$, let $\fix(q)$ denote the number of the fixed points of the right multiplication by $q$ on the set $\ol{H}\backslash Q$ of the right cosets, and let $\fix_C(q)$ denote the number of the fixed points $\ol{H}s$ with $\ol{\rho}(sqs^{-1})\in C$.
Then $\fix$ and $\fix_C$ are class functions on $Q$, and
\[\sum_{q\in Q}\fix(q)=\#Q,\qquad \sum_{q\in Q}\fix_C(q)=\#Q\,\frac{\#C}{\#G}.\]
\end{lem}

\begin{proof}
A coset $\ol{H}s$ is a fixed point of $q$ if and only if $sqs^{-1}\in \ol{H}$ holds, and the condition $\ol{\rho}(sqs^{-1})\in C$ does not depend on the choice of $s$ in the coset, because $C$ is closed under conjugation.
If $q$ is replaced by $aqa^{-1}$ with $a\in Q$, then the fixed points $\ol{H}s$ of $q$ correspond to the fixed points $\ol{H}sa^{-1}$ of $aqa^{-1}$, and $(sa^{-1})(aqa^{-1})(sa^{-1})^{-1}=sqs^{-1}$ holds.
Hence $\fix$ and $\fix_C$ are class functions.
We count the pairs $(\ol{H}s,q)$ with $sqs^{-1}\in \ol{\rho}^{-1}(C)$.
For a fixed coset $\ol{H}s$, the elements $q$ of such pairs are the elements of $s^{-1}\,\ol{\rho}^{-1}(C)\,s$, so that
\[\sum_{q\in Q}\fix_C(q)=\#(\ol{H}\backslash Q)\cdot \#\ol{\rho}^{-1}(C)
=\frac{\#Q}{\#\ol{H}}\cdot\frac{\#C\,\#\ol{H}}{\#G}
=\#Q\,\frac{\#C}{\#G}.\]
The first equality of the lemma is the case in which $G$ is trivial.
\end{proof}

\begin{rem} \label{rem.burnside}
The first equality of \Cref{lem.count} is Burnside's lemma for the action of $Q$ on $\ol{H}\backslash Q$: the mean value of the number of fixed points over $Q$ equals the number of orbits, which is $1$ because the action is transitive.
The second equality is an instance of Frobenius reciprocity.
Indeed, the function $\fix_C$ is the class function on $Q$ induced from the indicator function of $\ol{\rho}^{-1}(C)$ on $\ol{H}$, and the mean value of an induced class function over $Q$ equals the mean value of the original function over $\ol{H}$.
In \Cref{sec.compact}, an induced representation plays the same role.
In \Cref{eg.running}, we have $\fix(0)=\fix(2)=2$ and $\fix(1)=\fix(3)=0$, with the sum $4=\#Q$.
\end{rem}

\begin{prop} \label{prop.degree.one}
Assume that $(K_i)_i$ obeys the Chebotarev law in $M$.
\begin{enumerate}
\item We have $\#\mca{D}(j)\sim j$ as $j\to\infty$.
\item Let $m\in \Z_{\geq 1}$ be such that $L\subset L_m$ holds, put $Y=N-h^{-1}(L_m)$, let $\rho\colon \pi_1(Y)\to G$ be a surjective homomorphism onto a finite group $G$, and let $C\subset G$ be a conjugacy class.
Then the number of the components $K'\in \mca{D}(j)-\mca{D}(m)$ with $\rho([K'])=C$ is asymptotic to $(\#C/\#G)\,j$ as $j\to\infty$.
\end{enumerate}
\end{prop}

\begin{proof}
We first prove \textup{(2)}, with the notation of \Cref{sec.cover}.
The kernel of $\rho$ is a subgroup of finite index of $H$, and hence of $\Pi$.
Let $\mca{N}=\bigcap_{s\in \Pi}s\,(\ker\rho)\,s^{-1}$, which is a normal subgroup of finite index of $\Pi$ contained in $H$, and put $Q=\Pi/\mca{N}$ and $\ol{H}=H/\mca{N}$.
Then $\rho$ induces a surjection $\ol{\rho}\colon \ol{H}\to G$.
Let $i>m$, and let $q_i\in Q$ be an element of the image of the class $[K_i]\subset \Pi$.
By \Cref{cor.orbits.finite}, the components of degree one of $h^{-1}(K_i)$ correspond to the fixed points $\ol{H}s$ of $q_i$ on $\ol{H}\backslash Q$, and if $K'$ corresponds to $\ol{H}s$, then $\rho([K'])$ is the conjugacy class of $\ol{\rho}(sq_is^{-1})$ in $G$.
Hence $h^{-1}(K_i)$ has $\fix(q_i)$ components of degree one, and $\fix_C(q_i)$ of them satisfy $\rho([K'])=C$, in the notation of \Cref{lem.count}.
By \eqref{eq.law.class} for the surjection $\Pi\to Q$, the mean value of a class function on $Q$ over $q_{m+1},\dots,q_j$ converges to its mean value over $Q$ as $j\to\infty$.
We apply this to $\fix_C$ and obtain
\[\lim_{j\to\infty}\frac1j\sum_{m<i\leq j}\fix_C(q_i)=\frac1{\#Q}\sum_{q\in Q}\fix_C(q)=\frac{\#C}{\#G}\]
by \Cref{lem.count}.

\textup{(1)} By \textup{(2)} for the trivial group $G$, the components of degree one over $K_{m+1},\dots,K_j$ are asymptotic to $j$ in number, and at most $m\deg h$ components lie over $K_1,\dots,K_m$.
\end{proof}

\section{Compatible orderings} \label{sec.compatible}

In this section, we define the orderings of all components that differ from the count of \Cref{prop.degree.one} by a negligible number of components, and we prove that they obey the Chebotarev law and that they include the norm orderings and, more generally, the orderings induced by the length functions that satisfy two conditions.

\subsection{Definition} \label{subsec.compatible.dfn}

Let $(K'_\nu)_\nu$ be an ordering of the components of $h^{-1}(\mca{K})$, and put $A(\nu)=\{K'_1,\dots,K'_\nu\}$ for $\nu\in \Z_{\geq 1}$.
Let $J(\nu)\in \Z_{\geq 0}\cup\{\infty\}$ denote the supremum of the integers $j\geq 0$ with $\mca{D}(j)\subset A(\nu)$.
Thus, if $J(\nu)$ is finite, then it is the largest integer $j$ such that every component of degree one over $K_1,\dots,K_j$ is among $K'_1,\dots,K'_\nu$.
A knot $K_i$ with no component of degree one imposes no condition, so that $J(\nu)$ may exceed the indices of the knots $h(K'_1),\dots,h(K'_\nu)$.
We have $J(\nu)=\infty$ if and only if $A(\nu)$ contains $\mca{D}$.
If $(K_i)_i$ obeys the Chebotarev law, then $\mca{D}$ is infinite by \Cref{prop.degree.one} \textup{(1)}, and $J(\nu)$ is finite for every $\nu$.

\begin{dfn} \label{dfn.compatible}
An ordering $(K'_\nu)_{\nu\in \Z_{\geq 1}}$ of the components of $h^{-1}(\mca{K})$ is said to be \emph{compatible} if the following two conditions hold.
\begin{enumerate}
\item[\textup{(C1)}] The number of the components of degree one among $K'_1,\dots,K'_\nu$ that lie over some $K_i$ with $i>J(\nu)$ is $o(\nu)$ as $\nu\to\infty$.
\item[\textup{(C2)}] The number of components of degree at least two among $K'_1,\dots,K'_\nu$ is $o(\nu)$ as $\nu\to\infty$.
\end{enumerate}
\end{dfn}

The condition \textup{(C1)} states that the components of degree one appear in the order of their images, up to a negligible number of them, and \textup{(C2)} states that the components of higher degree have density zero.
If $J(\nu)$ is finite, then $A(\nu)$ is the disjoint union of $\mca{D}(J(\nu))$, of the set counted in \textup{(C1)}, and of the set counted in \textup{(C2)}; see \Cref{fig.compatible}.
Hence, if $J(\nu)$ is finite for every $\nu$, then the ordering is compatible if and only if
\begin{equation} \label{eq.compare}
\#\bigl(A(\nu)-\mca{D}(J(\nu))\bigr)=o(\nu)
\end{equation}
holds as $\nu\to\infty$, that is, if and only if all but $o(\nu)$ of the first $\nu$ components are the components of degree one over $K_1,\dots,K_{J(\nu)}$.

\begin{figure}[ht]
\centering
\begin{tikzpicture}[x=1cm,y=1cm]
\draw (0,0) rectangle (13,0.7);
\draw (6.2,0) -- (6.2,0.7);
\draw (10,0) -- (10,0.7);
\node at (3.1,0.35) {$\mca{D}(J(\nu))$};
\node at (8.1,0.35) {\small\textup{(C1)}};
\node at (11.5,0.35) {\small\textup{(C2)}};
\draw[decorate,decoration={brace,amplitude=5pt}] (0,0.8) -- (13,0.8) node[midway,above=6pt] {$A(\nu)=\{K'_1,\dots,K'_\nu\}$};
\node[below,align=center] at (3.1,-0.05) {\small degree one,\\ \small over $K_1,\dots,K_{J(\nu)}$};
\node[below,align=center] at (8.1,-0.05) {\small degree one,\\ \small over $K_i$ with $i>J(\nu)$};
\node[below,align=center] at (11.5,-0.05) {\small degree\\ \small at least two};
\end{tikzpicture}
\caption{The first $\nu$ components of an ordering, sorted into three sets. The ordering is compatible if the second and the third set, which are counted in \textup{(C1)} and \textup{(C2)}, have $o(\nu)$ elements.}
\label{fig.compatible}
\end{figure}
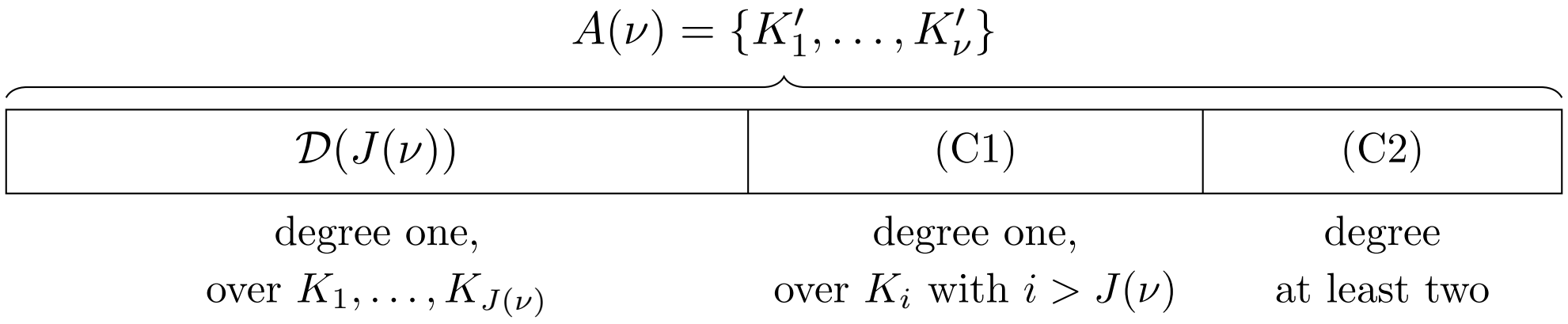

A set $S$ of components of $h^{-1}(\mca{K})$ is said to have the \emph{natural density} $d\in \R$ with respect to an ordering $(K'_\nu)_\nu$ if $\#(S\cap A(\nu))/\nu$ converges to $d$ as $\nu\to\infty$.
A change of the positions of finitely many components affects neither the compatibility nor the natural densities.

\begin{lem} \label{lem.finite.change}
Let $(K'_\nu)_\nu$ and $(K''_\nu)_\nu$ be two orderings of the components of $h^{-1}(\mca{K})$ that induce the same order on the complement of a finite set $E$ of components.
Then $\{K'_1,\dots,K'_\nu\}=\{K''_1,\dots,K''_\nu\}$ holds for every large $\nu$.
In particular, one of the two orderings is compatible if and only if the other is, and a set of components has the natural density $d$ with respect to one of them if and only if it has the natural density $d$ with respect to the other.
\end{lem}

\begin{proof}
If $\nu$ is so large that both sets contain $E$, then each of them consists of $E$ and of the first $\nu-\#E$ components of the complement of $E$ in the common order.
\end{proof}

\subsection{Comparison with the components of degree one}

\begin{lem} \label{lem.compare}
Assume that $(K_i)_i$ obeys the Chebotarev law in $M$, and let $(K'_\nu)_\nu$ be a compatible ordering of the components of $h^{-1}(\mca{K})$, with $A(\nu)$ and $J(\nu)$ as in \Cref{subsec.compatible.dfn}.
\begin{enumerate}
\item We have $J(\nu)\sim \nu$ as $\nu\to\infty$.
\item If $f$ is a bounded complex function on the set of the components of $h^{-1}(\mca{K})$, then the difference
\[\frac1\nu\sum_{\nu'\leq \nu}f(K'_{\nu'})-\frac1{J(\nu)}\sum_{K'\in \mca{D}(J(\nu))}f(K')\]
converges to $0$ as $\nu\to\infty$; the second term is defined if $\nu$ is large, by \textup{(1)}.
\item A set $S$ of components of $h^{-1}(\mca{K})$ has the natural density $d$ with respect to $(K'_\nu)_\nu$ if and only if $\#(S\cap \mca{D}(j))/j$ converges to $d$ as $j\to\infty$.
\end{enumerate}
\end{lem}

\begin{proof}
\textup{(1)} Recall that $J(\nu)$ is finite for every $\nu$, because $(K_i)_i$ obeys the Chebotarev law.
Every component belongs to $A(\nu)$ if $\nu$ is large, so that $J(\nu)\to\infty$ holds as $\nu\to\infty$.
By \eqref{eq.compare}, we have $\nu=\#\mca{D}(J(\nu))+o(\nu)$.
Since $\#\mca{D}(J(\nu))\sim J(\nu)$ holds by \Cref{prop.degree.one} \textup{(1)}, we obtain $J(\nu)\sim \nu$.

\textup{(2)} Let $\Sigma_1$ and $\Sigma_2$ denote the sums of $f$ over $A(\nu)$ and over $\mca{D}(J(\nu))$, respectively.
The difference in the assertion equals
\[\frac{\Sigma_1-\Sigma_2}{\nu}+\Bigl(\frac1\nu-\frac1{J(\nu)}\Bigr)\Sigma_2.\]
The number $\Sigma_1-\Sigma_2$ is the sum of $f$ over $A(\nu)-\mca{D}(J(\nu))$, which is $o(\nu)$ by \eqref{eq.compare}, because $f$ is bounded.
We have $\Sigma_2=O(\nu)$, because $\mca{D}(J(\nu))$ has at most $\nu$ elements, and $1/\nu-1/J(\nu)=o(1/\nu)$ holds by $J(\nu)\sim\nu$.
Hence both terms converge to $0$ as $\nu\to\infty$.

\textup{(3)} By \textup{(2)} for the indicator function of $S$, the set $S$ has the natural density $d$ with respect to $(K'_\nu)_\nu$ if and only if $\#(S\cap \mca{D}(J(\nu)))/J(\nu)$ converges to $d$ as $\nu\to\infty$.
If $\#(S\cap \mca{D}(j))/j$ converges to $d$ as $j\to\infty$, then that condition holds, because $J(\nu)\to\infty$ holds as $\nu\to\infty$ by \textup{(1)}.
We prove the converse.
The function $J$ is non-decreasing, because the sets $A(\nu)$ increase with $\nu$, and it is unbounded.
Let $j\in \Z_{\geq 1}$ satisfy $j\geq J(1)$, and let $\nu\in \Z_{\geq 1}$ be such that $J(\nu)\leq j<J(\nu+1)$ holds.
We have $\nu\to\infty$ as $j\to\infty$.
The inclusions $\mca{D}(J(\nu))\subset \mca{D}(j)\subset \mca{D}(J(\nu+1))$ hold.
By \eqref{eq.compare} for $\nu$ and for $\nu+1$, each of the two outer sets has $\nu+o(\nu)$ elements, so that they differ by $o(\nu)$ elements, and $j\sim \nu$ holds by \textup{(1)}.
Hence $\#(S\cap \mca{D}(j))/j-\#(S\cap \mca{D}(J(\nu)))/J(\nu)$ converges to $0$ as $j\to\infty$.
\end{proof}

\subsection{The main theorem} \label{subsec.main}

\begin{thm} \label{thm.compatible}
Assume that $(K_i)_i$ obeys the Chebotarev law in $M$.
Then every compatible ordering of the components of $h^{-1}(\mca{K})$ obeys the Chebotarev law in $N$.
Moreover, if a set of components of $h^{-1}(\mca{K})$ has the natural density $d$ with respect to one compatible ordering, then it has the natural density $d$ with respect to every compatible ordering.
\end{thm}

\begin{proof}
Let $(K'_\nu)_\nu$ be a compatible ordering.
We verify the condition of \Cref{dfn.Chebotarev} for the sequence $(K'_\nu)_\nu$ in $N$.
Let $n\in \Z_{\geq 1}$, put $L'=\bigcup_{\nu\leq n}K'_\nu$, which plays the role of $L_n$ in that definition, let $G$ be a finite group, let $\rho\colon \pi_1(N-L')\to G$ be a surjective homomorphism, and let $C\subset G$ be a conjugacy class.
Choose $m\in \Z_{\geq 1}$ such that $L_m$ contains the branch locus $L$ of $h$ and the link $h(L')$, and put $Y=N-h^{-1}(L_m)$.
The inclusion $Y\subset N-L'$ induces a surjection $\pi_1(Y)\to \pi_1(N-L')$, and we write $\rho_Y$ for the composite $\pi_1(Y)\to G$.
Let $S$ denote the set of the components $K'\not\subset L'$ of $h^{-1}(\mca{K})$ with $\rho([K'])=C$.
If a component $K'$ lies in $Y$, then $\rho([K'])=\rho_Y([K'])$ holds, where the second class is taken in $\pi_1(Y)$.
At most $m\deg h$ components do not lie in $Y$.
Hence \Cref{prop.degree.one} \textup{(2)} for $\rho_Y$ shows that $\#(S\cap \mca{D}(j))/j$ converges to $\#C/\#G$ as $j\to\infty$, and by \Cref{lem.compare} \textup{(3)} the set $S$ has the natural density $\#C/\#G$ with respect to $(K'_\nu)_\nu$.
This is the Chebotarev law in $N$.
The second assertion also follows from \Cref{lem.compare} \textup{(3)}, because the condition there does not involve the ordering of the components.
\end{proof}

\begin{prop} \label{prop.norm.compatible}
Assume that $(K_i)_i$ obeys the Chebotarev law in $M$.
Then every norm ordering of the components of $h^{-1}(\mca{K})$ is compatible.
\end{prop}

\begin{proof}
Finitely many components have norm at most $X$ for each $X$, so that norm orderings exist.
Let $(K'_\nu)_\nu$ be a norm ordering, let $\nu\in \Z_{\geq 1}$, and put $X=\mathrm{N}(K'_\nu)$, which is a positive integer; we have $X\to\infty$ as $\nu\to\infty$.
Every component of degree one over $K_1,\dots,K_{X-1}$ has norm less than $X$, so that it precedes $K'_\nu$.
Hence $\mca{D}(X-1)\subset A(\nu)$ holds, which implies $J(\nu)\geq X-1$ and $\nu\geq \#\mca{D}(X-1)$, and $\#\mca{D}(X-1)\sim X$ holds by \Cref{prop.degree.one} \textup{(1)}.
Let $K'$ be a component of degree one among $K'_1,\dots,K'_\nu$ that lies over some $K_i$ with $i>J(\nu)$.
Its norm $i$ is at most $X$, because $K'$ is among the first $\nu$ components, and it is at least $X$, because $i>J(\nu)\geq X-1$ holds.
Hence $K'$ lies over $K_X$, so that the number in \textup{(C1)} is at most $\deg h$.
A component of degree $k\geq 2$ among $K'_1,\dots,K'_\nu$ lies over some $K_i$ with $i^{k}\leq X$, and hence with $i\leq X^{1/2}$, so that the number in \textup{(C2)} is at most $\deg h\cdot X^{1/2}$.
Since $\nu\geq \#\mca{D}(X-1)$ and $\#\mca{D}(X-1)\sim X$ hold, both numbers are $o(\nu)$ as $\nu\to\infty$.
\end{proof}

\Cref{thmA.stable} follows from \Cref{thm.compatible} and \Cref{prop.norm.compatible}.

\begin{rem} \label{rem.threshold}
The number of components of a given norm $X$ is at most $(\deg h)^{2}$, because at most one $i$ satisfies $i^{k}=X$ for each $k\leq \deg h$.
Hence the Chebotarev law for a norm ordering is equivalent to its version in which the components are counted by the threshold $\mathrm{N}(K')\leq X$: for $L'$, $\rho$, and $C$ as in the proof of \Cref{thm.compatible}, the proportion of the components $K'\not\subset L'$ with $\rho([K'])=C$ among the components with $\mathrm{N}(K')\leq X$ converges to $\#C/\#G$ as $X\to\infty$.
\end{rem}

\begin{rem} \label{rem.number.fields}
The proof of \Cref{thmA.stable} is the counterpart of the following deduction in number theory.
Let $E/F$ be a finite Galois extension of number fields, let $\wt{E}$ denote the Galois closure of $E$ over $\Q$, and put $Q=\Gal(\wt{E}/\Q)$ and $\ol{H}=\Gal(\wt{E}/F)$, with the restriction $\ol{\rho}\colon \ol{H}\to \Gal(E/F)$.
If a prime number $p$ is unramified in $\wt{E}$ and $q\in Q$ is an element of its Frobenius class, then the prime ideals of $F$ over $p$ correspond to the orbits of $q$ on $\ol{H}\backslash Q$, and an orbit with $k$ elements corresponds to a prime ideal of residue degree $k$; compare \cite[Proposition 20 and Remark 21]{Ueki7}.
If the Chebotarev law in $M$ is replaced by the Chebotarev density theorem for $\wt{E}/\Q$, in its form for the natural density, then the same argument yields the density theorem for $E/F$, with the prime ideals of $F$ ordered by the norm.
\end{rem}

\subsection{Orderings induced by a length function} \label{subsec.lambda}

The norm orderings are the case $\lambda(K_i)=\log i$ of the following orderings, and \Cref{prop.norm.compatible} extends to them under two conditions on $\lambda$.

\begin{dfn} \label{dfn.lambda}
Let $\lambda$ be a function that assigns a real number $\lambda(K_i)\geq 0$ to every knot $K_i$.
The function $\lambda$ is called a \emph{length function} for $(K_i)_i$ if $\lambda(K_i)\leq \lambda(K_j)$ holds for all $i<j$ and the number $\pi_\lambda(T)=\#\{i\mid \lambda(K_i)\leq T\}$ is finite for every $T\in \R$.
For a length function $\lambda$, the \emph{induced length} of a component $K'$ of degree $k$ over $K_i$ is defined to be $\lambda(K')=k\,\lambda(K_i)$, and an ordering $(K'_\nu)_\nu$ of the components of $h^{-1}(\mca{K})$ is said to be \emph{induced by $\lambda$} if $\lambda(K'_\nu)\leq \lambda(K'_{\nu'})$ holds for all $\nu<\nu'$.
\end{dfn}

Two orderings induced by $\lambda$ differ only in the order among the components of equal induced length; for example, two components of degree one over the same knot have equal induced length.
We consider the following two conditions on a length function $\lambda$, as $T\to\infty$.
\begin{enumerate}
\item[\textup{(L1)}] $\#\{i\mid \lambda(K_i)=T\}=o(\pi_\lambda(T))$.
\item[\textup{(L2)}] $\pi_\lambda(T/2)=o(\pi_\lambda(T))$.
\end{enumerate}
The condition \textup{(L1)} states that the knots of length exactly $T$ are negligible in number among the knots of length at most $T$, and \textup{(L2)} states that the number of the knots of length at most $T$ grows fast with $T$.
We call \textup{(L2)} the \emph{growth condition}.

\begin{thm} \label{thm.lambda}
Assume that $(K_i)_i$ obeys the Chebotarev law in $M$, and let $\lambda$ be a length function for $(K_i)_i$ satisfying \textup{(L1)} and \textup{(L2)}.
Then every ordering of the components of $h^{-1}(\mca{K})$ induced by $\lambda$ is compatible.
In particular, it obeys the Chebotarev law in $N$, and a set of components has the natural density $d$ with respect to it if and only if the set has the natural density $d$ with respect to a norm ordering.
\end{thm}

\begin{proof}
The second assertion follows from the first assertion by \Cref{thm.compatible} and \Cref{prop.norm.compatible}.
We prove the first assertion in the same way as \Cref{prop.norm.compatible}.
Finitely many components satisfy $\lambda(K')\leq T$ for each $T$, so that orderings induced by $\lambda$ exist.
Let $(K'_\nu)_\nu$ be such an ordering, let $\nu\in \Z_{\geq 1}$, and put $T=\lambda(K'_\nu)$; we have $T\to\infty$ as $\nu\to\infty$.
Let $j$ denote the number of the knots $K_i$ with $\lambda(K_i)<T$.
These knots are $K_1,\dots,K_j$, and we have $\pi_\lambda(T)-j=\#\{i\mid \lambda(K_i)=T\}$, so that $j\sim \pi_\lambda(T)$ holds by \textup{(L1)}.
As in the proof of \Cref{prop.norm.compatible}, we obtain $J(\nu)\geq j$ and $\nu\geq \#\mca{D}(j)\sim \pi_\lambda(T)$, and a component of degree one among $K'_1,\dots,K'_\nu$ that lies over some $K_i$ with $i>J(\nu)$ satisfies $\lambda(K_i)=T$.
Hence the number in \textup{(C1)} is at most $\deg h\cdot\#\{i\mid \lambda(K_i)=T\}$, which is $o(\pi_\lambda(T))$ by \textup{(L1)} and hence $o(\nu)$.
A component of degree $k\geq 2$ among $K'_1,\dots,K'_\nu$ lies over some $K_i$ with $k\,\lambda(K_i)\leq T$, and hence with $\lambda(K_i)\leq T/2$, so that the number in \textup{(C2)} is at most $\deg h\cdot \pi_\lambda(T/2)$, which is $o(\pi_\lambda(T))$ by \textup{(L2)} and hence $o(\nu)$.
\end{proof}

The condition \textup{(L2)} cannot be omitted (\Cref{sec.naive}), and for the covers of degree two it is necessary for the Chebotarev law (\Cref{thm.necessity}).

\begin{eg} \label{eg.length}
\textup{(1)} Let $\lambda(K_i)=\log i$.
Then $\pi_\lambda(T)$ is the integral part of $e^{T}$ for $T\geq 0$, and every value of $\lambda$ is attained once, so that \textup{(L1)} and \textup{(L2)} hold.
The induced length of a component $K'$ of degree $k$ over $K_i$ is $\log \mathrm{N}(K')$ with $\mathrm{N}(K')=i^{k}$, and the orderings induced by $\lambda$ are the norm orderings.

\textup{(2)} Let $\lambda(K_i)=\log p_i$, where $p_i$ denotes the $i$-th prime number.
Then $\pi_\lambda(T)$ is the number of the prime numbers at most $e^{T}$.
Every value of $\lambda$ is attained once, so that \textup{(L1)} holds, and \textup{(L2)} holds by the prime number theorem.
The orderings induced by $\lambda$ are the orderings by $p_i^{k}$, which is the norm used in \cite[Section 4]{GropperUekiWang-NU}.

\textup{(3)} Let $\lambda$ be a length function for $(K_i)_i$, and assume that $\pi_\lambda(T)\sim e^{\delta T}/(\delta T)$ holds as $T\to\infty$ for some $\delta>0$.
Then \textup{(L2)} holds, and the asymptotic formula yields
\[\#\{i\mid \lambda(K_i)=T\}\leq \#\{i\mid T-\varepsilon<\lambda(K_i)\leq T\}=(1-e^{-\delta\varepsilon}+o(1))\,\frac{e^{\delta T}}{\delta T}\]
for every $\varepsilon>0$, so that \textup{(L1)} holds as well.
The periods of the closed orbits of a flow satisfying a prime orbit theorem are of this kind; see \Cref{cor.flow}.
\end{eg}

\subsection{Closed orbits of flows} \label{subsec.flow}

Let $L^{*}\subset M$ be a finite link, which may be empty, and assume that the sequence $(K_i)_i$ consists of the components of $L^{*}$ and of the closed orbits of a flow on $M-L^{*}$, each of them appearing once, and that the closed orbits appear in the sequence in the order of their periods.
Here the period of a closed orbit means its least period.
The branch locus $L$ consists of components of $L^{*}$ and of closed orbits, so that the flow restricts to $M-(L^{*}\cup L)$, and the restriction lifts to a flow on $N-h^{-1}(L^{*}\cup L)$.
The closed orbits of the lifted flow are the components of $h^{-1}(\mca{K})$ over the closed orbits $K_i\not\subset L$, and the period of such a component of degree $k$ is $k$ times the period of $K_i$.

\begin{cor} \label{cor.flow}
In this situation, assume that $(K_i)_i$ obeys the Chebotarev law in $M$ and that the number of the closed orbits of period at most $T$ is asymptotic to $e^{\delta T}/(\delta T)$ as $T\to\infty$ for some $\delta>0$.
Then the closed orbits of the lifted flow, ordered by the period, with an arbitrary order among the closed orbits of equal period and with the finitely many remaining components of $h^{-1}(\mca{K})$ inserted at arbitrary positions, obey the Chebotarev law in $N$.
\end{cor}

\begin{proof}
Let $\lambda(K_i)$ be the period of $K_i$ if $K_i$ is a closed orbit, and let $\lambda(K_i)$ be the period of the next closed orbit in the sequence if $K_i$ is a component of $L^{*}$.
Then $\lambda$ is a length function for $(K_i)_i$, and it satisfies \textup{(L1)} and \textup{(L2)} by \Cref{eg.length} \textup{(3)}.
The period of a component over a closed orbit $K_i\not\subset L$ is its induced length.
Hence the ordering in the statement agrees with an ordering induced by $\lambda$ on the complement of a finite set of components.
It is compatible by \Cref{thm.lambda} and by \Cref{lem.finite.change}, and it obeys the Chebotarev law in $N$ by \Cref{thm.compatible}.
\end{proof}

\subsection{Stably Chebotarev sequences and stably generic links} \label{subsec.stably}

\begin{dfn} \label{dfn.stably}
The sequence $(K_i)_i$ is said to be \emph{stably Chebotarev} if, for every finite cover $h\colon N\to M$ branched along a finite sublink of $\mca{K}$, every norm ordering of the components of $h^{-1}(\mca{K})$ obeys the Chebotarev law in $N$.
An infinite link is called a \emph{stably Chebotarev link} if it is the union of a stably Chebotarev sequence.
\end{dfn}

\begin{cor} \label{cor.stably}
The sequence $(K_i)_i$ obeys the Chebotarev law in $M$ if and only if it is stably Chebotarev.
\end{cor}

\begin{proof}
If $(K_i)_i$ obeys the Chebotarev law, then it is stably Chebotarev by \Cref{thmA.stable}.
For the identity of $M$, every component has degree one, and the only norm ordering is the sequence $(K_i)_i$ itself, so that a stably Chebotarev sequence obeys the law.
\end{proof}

\begin{rem} \label{rem.removal}
The notion of a stably Chebotarev sequence has two variants in the literature.
In \cite[Definition 2.11]{GropperUekiWang-NU}, the components are ordered by the induced length $k\,\ell(K_i)$ for a non-decreasing function $\ell$ of the knots, which is chosen to be $\ell(K_i)=\log p_i$ in Section 4 of that article.
Every sequence obeying the Chebotarev law has that property for every length function satisfying \textup{(L1)} and \textup{(L2)} by \Cref{thm.lambda}, and in particular for $\log p_i$ (\Cref{eg.length} \textup{(2)}).
In \cite[Definition 14]{Ueki7}, the components over the branch locus $L$ are removed from the preimage, and the ordering of the remaining components is not specified.
Every sequence obeying the Chebotarev law has that property for the norm orderings, because the law is preserved under that removal.
Indeed, let $(K'_\nu)_\nu$ be a norm ordering, and let $(\wt{K}_\mu)_\mu$ denote the sequence obtained from it by removing the components over $L$, which are finitely many.
For every $n\in \Z_{\geq 1}$, the link $\bigcup_{\mu\leq n}\wt{K}_\mu$ is contained in $\bigcup_{\nu\leq n'}K'_\nu$ for some $n'\in \Z_{\geq 1}$, so that a surjective homomorphism from $\pi_1(N-\bigcup_{\mu\leq n}\wt{K}_\mu)$ onto a finite group defines a surjective homomorphism from $\pi_1(N-\bigcup_{\nu\leq n'}K'_\nu)$, with the same values on the classes of the components $K'_\nu$ with $\nu>n'$.
The positions of a component in the two sequences differ by a bounded amount, so that the Chebotarev law for $(\wt{K}_\mu)_\mu$ follows from that for $(K'_\nu)_\nu$.
\end{rem}

Recall that the link $\mca{K}$ is said to be \emph{stably generic} if, for every finite cover $h\colon N\to M$ branched along a finite sublink of $\mca{K}$ and every finite sublink $L'$ of $h^{-1}(\mca{K})$, the group $H_1(N-L')$ is generated by the components of $h^{-1}(\mca{K})-L'$ \cite{Mihara2019Canada}; we use the formulation of \cite[Definition 2]{Ueki7}.
The following corollary is the main result of \cite{Ueki7}, and \Cref{thmA.stable} yields another proof of it.

\begin{cor}[{\cite[Theorem 3]{Ueki7}}] \label{cor.generic}
If $(K_i)_i$ obeys the Chebotarev law in $M$, then $\mca{K}$ is a stably generic link.
\end{cor}

\begin{proof}
Since $h$ is an arbitrary finite cover branched along a finite sublink of $\mca{K}$, it suffices to prove that the components of $h^{-1}(\mca{K})-L'$ generate $H_1(N-L')$ for every finite sublink $L'$ of $h^{-1}(\mca{K})$.
Let $(K'_\nu)_\nu$ be a norm ordering, and choose $n\in \Z_{\geq 1}$ such that $L'$ is contained in $L'_n=\bigcup_{\nu\leq n}K'_\nu$.
Assume that the components of $h^{-1}(\mca{K})-L'$ do not generate $H_1(N-L')$.
Then, as in the proof of \cite[Lemma 8]{Ueki7}, there is a surjective homomorphism $H_1(N-L')\to \Z/p\Z$ for some prime number $p$ that sends all these components to $0$.
The composite $\pi_1(N-L'_n)\to \pi_1(N-L')\to H_1(N-L')\to \Z/p\Z$ is surjective, and it sends $[K'_\nu]$ to $0$ for every $\nu>n$.
This contradicts \Cref{thmA.stable}, by which every element of $\Z/p\Z$ has the density $1/p$.
\end{proof}

\section{Towers} \label{sec.towers}

Let $h'\colon N'\to N$ be a finite cover branched along a finite sublink of $h^{-1}(\mca{K})$.
A composite of finite branched covers is a finite branched cover of the base: the map $h\circ h'\colon N'\to M$ is a finite cover branched along a finite sublink of $\mca{K}$.
Hence \Cref{thmA.stable} applies to $N'$ directly, with the norm measured by the index in the base $M$; for a family of covers of a fixed base, as in \cite{GropperUekiWang-NU}, that is the natural convention.

There is a second construction.
A compatible ordering $(K'_\nu)_\nu$ of the components of $h^{-1}(\mca{K})$ obeys the Chebotarev law in $N$, so that \Cref{thmA.stable} also applies to the cover $h'$ and to the sequence $(K'_\nu)_\nu$ in place of $h$ and $(K_i)_i$.
The orderings of the components of $(h\circ h')^{-1}(\mca{K})$ that are obtained in this way obey the law in $N'$ as well.
The two constructions may produce different orderings.
Indeed, let $K'$ be a component of $h^{-1}(\mca{K})$ of degree one over $K_i$.
Its norm is $i$, whereas its position $\nu$ in a norm ordering of the components of $h^{-1}(\mca{K})$ is only asymptotic to $i$, by \Cref{prop.degree.one} \textup{(1)} and because the components of higher degree have density zero.
A component of degree $k$ over $K'$ has the norm $i^{k}$ in the first construction and the norm $\nu^{k}$ in the second construction.
\Cref{dfn.compatible} applies to every finite branched cover and to every sequence of knots; an ordering of the components of $(h\circ h')^{-1}(\mca{K})$ is said to be compatible with respect to $h'$ and $(K'_\nu)_\nu$ if it satisfies \textup{(C1)} and \textup{(C2)} for $h'$ and $(K'_\nu)_\nu$ in place of $h$ and $(K_i)_i$.
A norm ordering with respect to $h'$ and $(K'_\nu)_\nu$ is defined in the same way, with the norm $\nu^{k}$ of a component of degree $k$ over $K'_\nu$.
The following lemma shows that the two constructions are consistent.

\begin{lem} \label{lem.tower}
Assume that $(K_i)_i$ obeys the Chebotarev law in $M$.
Let $(K'_\nu)_\nu$ be a compatible ordering of the components of $h^{-1}(\mca{K})$, and let $(K''_\mu)_\mu$ be an ordering of the components of $(h\circ h')^{-1}(\mca{K})$ that is compatible with respect to $h'$ and to the sequence $(K'_\nu)_\nu$.
Then $(K''_\mu)_\mu$ is compatible with respect to $h\circ h'$ and to the sequence $(K_i)_i$.
\end{lem}

\begin{proof}
A component $K''$ has degree one over $M$ if and only if it has degree one over its image $K'$ in $N$ and $K'$ has degree one over $M$.
Let $J'(\mu)$ and $J(\nu)$ denote the functions of \Cref{subsec.compatible.dfn} for the ordering $(K''_\mu)_\mu$ with respect to $h'$ and for the ordering $(K'_\nu)_\nu$ with respect to $h$, and let $\mu$ be so large that $J'(\mu)\geq 1$ holds.
Every component of degree one over $K_1,\dots,K_{J(J'(\mu))}$ is then among $K''_1,\dots,K''_\mu$, so that the corresponding function for $h\circ h'$ is at least $J(J'(\mu))$, and it suffices to count the components over $K_i$ with $i>J(J'(\mu))$.
By \Cref{thm.compatible}, the sequence $(K'_\nu)_\nu$ obeys the Chebotarev law in $N$, so that \Cref{lem.compare} \textup{(1)} for $h'$ yields $J'(\mu)\sim \mu$.
A component of degree one among $K''_1,\dots,K''_\mu$ that lies over some $K_i$ with $i>J(J'(\mu))$ either lies over some $K'_\nu$ with $\nu>J'(\mu)$, or it lies over one of the components of degree one among $K'_1,\dots,K'_{J'(\mu)}$ that lie over some $K_i$ with $i>J(J'(\mu))$.
The components of the first kind are $o(\mu)$ in number by \textup{(C1)} for $h'$, and those of the second kind are at most $\deg h'$ times $o(J'(\mu))=o(\mu)$ in number by \textup{(C1)} for $h$.
This is \textup{(C1)}.

A component of degree at least two over $M$ either has degree at least two over $N$, or it has degree one over a component $K'$ of degree at least two.
The components of the first kind among $K''_1,\dots,K''_\mu$ are $o(\mu)$ in number by \textup{(C2)} for $h'$.
The components of the second kind among $K''_1,\dots,K''_\mu$ lie over $K'_1,\dots,K'_{J'(\mu)}$ up to $o(\mu)$ of them by \textup{(C1)} for $h'$, they are at most $\deg h'$ over each $K'$, and the $K'$ of degree at least two among $K'_1,\dots,K'_{J'(\mu)}$ are $o(J'(\mu))=o(\mu)$ in number by \textup{(C2)} for $h$.
This is \textup{(C2)}.
\end{proof}

\begin{cor} \label{cor.tower}
Assume that $(K_i)_i$ obeys the Chebotarev law in $M$, let $(K'_\nu)_\nu$ be a compatible ordering of the components of $h^{-1}(\mca{K})$, and let $(K''_\mu)_\mu$ be a norm ordering of the components of $(h\circ h')^{-1}(\mca{K})$ with respect to $h'$ and $(K'_\nu)_\nu$.
Then $(K''_\mu)_\mu$ obeys the Chebotarev law in $N'$, and a set of components of $(h\circ h')^{-1}(\mca{K})$ has the natural density $d$ with respect to $(K''_\mu)_\mu$ if and only if the set has the natural density $d$ with respect to a norm ordering for $h\circ h'$ and $(K_i)_i$.
\end{cor}

\begin{proof}
The sequence $(K'_\nu)_\nu$ obeys the Chebotarev law in $N$ by \Cref{thm.compatible}, so that $(K''_\mu)_\mu$ is compatible with respect to $h'$ and $(K'_\nu)_\nu$ by \Cref{prop.norm.compatible}.
By \Cref{lem.tower}, it is compatible with respect to $h\circ h'$ and $(K_i)_i$, and the assertions follow from \Cref{thm.compatible} and \Cref{prop.norm.compatible}.
\end{proof}

\section{Compact Lie groups} \label{sec.compact}

Recall that a connected compact Lie group is semisimple if and only if its center is finite; in particular we regard the trivial group as semisimple.

\begin{dfn} \label{dfn.compact}
The sequence $(K_i)_i$ is said to \emph{obey the Chebotarev law for compact groups} if, for every $n\in \Z_{\geq 1}$, every compact Lie group $G$ whose identity component is semisimple, every homomorphism $\rho\colon \pi_1(M-L_n)\to G$ with dense image, and every continuous class function $\varphi\in C(G,\C)$,
\[\lim_{\nu\to \infty}\frac1\nu\sum_{j=n+1}^{\nu}\varphi\bigl(\rho([K_j])\bigr)
=\int_G \varphi(g)\,dg,\]
where $dg$ denotes the Haar probability measure and $\varphi(\rho([K_j]))$ denotes the value of $\varphi$ at $\rho(\gamma)$ for an element $\gamma$ of the class $[K_j]$.
\end{dfn}

A finite group is a compact Lie group whose identity component is trivial, so that the Chebotarev law for compact groups implies the law of \Cref{dfn.Chebotarev}.

The proof of \Cref{prop.degree.one} used a finite quotient $Q=\Pi/\mca{N}$ such that $\mca{N}$ is contained in $H$ and in the kernel of $\rho$.
If $G$ is infinite, then there is no such finite quotient, and an induced representation takes its place.
A homomorphism $\rho\colon H\to G$ and a representation $V$ of $G$ define the composite $\rho_V$ of $\rho$ with $V$ and the representation $\Ind\rho_V$ of $\Pi$ induced from $\rho_V$.
The character of an induced representation at $\gamma\in \Pi$ is a sum over the fixed points of $\gamma$ on $H\backslash \Pi$, so that the character of $\Ind\rho_V$ at the class $[K_i]$ is the sum of the character of $V$ over the components of degree one over $K_i$ (see the proof of \Cref{prop.degree.one.compact}).
The Chebotarev law for compact groups in $M$ applies to $\Ind\rho_V$ by the following lemma.

\begin{lem} \label{lem.induced}
Let $\Pi$ be a group, let $H\subset \Pi$ be a subgroup of finite index, let $G$ be a compact Lie group whose identity component is semisimple, let $\rho\colon H\to G$ be a homomorphism with dense image, and let $V$ be a continuous finite-dimensional unitary representation of $G$.
Let $\rho_V$ denote the composite of $\rho$ with $V$, let $\Ind\rho_V$ denote the representation of $\Pi$ induced from $\rho_V$, and let $G'$ denote the closure of the image of $\Ind\rho_V$ in the unitary group.
Then the identity component of $G'$ is semisimple.
\end{lem}

\begin{proof}
Let $\mca{N}$ denote the intersection of the conjugates of $H$ in $\Pi$, which is a normal subgroup of finite index of $\Pi$, and let $R\subset \Pi$ be a set of representatives of the right cosets of $H$ in $\Pi$.
By the definition of the induced representation, the restriction of $\Ind\rho_V$ to $\mca{N}$ is the direct sum of the representations $\sigma_s\colon x\mapsto \rho_V(sxs^{-1})$ of $\mca{N}$ for $s\in R$; this is a case of Mackey's formula for the restriction of an induced representation.
Let $G_1$ denote the closure of $\rho(\mca{N})$ in $G$.
Since $\rho(\mca{N})$ has finite index in $\rho(H)$ and $\rho(H)$ is dense in $G$, the group $G_1$ is a closed subgroup of finite index of $G$, so that it contains the identity component $G^{\circ}$.
Let $s\in R$.
Since $\mca{N}$ is a normal subgroup of $\Pi$, we have $\sigma_s(\mca{N})=\rho_V(\mca{N})$, so that the closure of $\sigma_s(\mca{N})$ is the image of $G_1$ under $V$.
The identity component of this closure is the image of $G^{\circ}$ under $V$; it is a quotient of $G^{\circ}$, so that it is semisimple and its center is finite.
The closure of $\Ind\rho_V(\mca{N})$ has finite index in $G'$, so that its identity component is $(G')^{\circ}$, and it projects onto the closure of $\sigma_s(\mca{N})$ for every $s\in R$.
Hence $(G')^{\circ}$ is a closed connected subgroup of the product of the identity components of these closures, and it surjects onto each factor.
The center of $(G')^{\circ}$ therefore injects into the product of the centers of the factors, and it is finite.
Hence $(G')^{\circ}$ is semisimple.
\end{proof}

\begin{prop} \label{prop.degree.one.compact}
Assume that $(K_i)_i$ obeys the Chebotarev law for compact groups in $M$.
Let $m\in \Z_{\geq 1}$ be such that $L\subset L_m$ holds, put $Y=N-h^{-1}(L_m)$, let $G$ be a compact Lie group whose identity component is semisimple, let $\rho\colon \pi_1(Y)\to G$ be a homomorphism with dense image, and let $\varphi\in C(G,\C)$ be a continuous class function.
Then
\[\lim_{j\to\infty}\frac1j\sum_{K'\in \mca{D}(j)-\mca{D}(m)}\varphi\bigl(\rho([K'])\bigr)=\int_G \varphi(g)\,dg\]
holds.
\end{prop}

\begin{proof}
We use the notation of \Cref{sec.cover}, so that $\rho$ is a homomorphism $H\to G$.
By the Peter--Weyl theorem, the characters of the irreducible unitary representations of $G$ span a dense subspace of the space of continuous class functions on $G$.
Both sides of the assertion depend continuously on $\varphi$ in the supremum norm, uniformly in $j$, because the sum has at most $j\deg h$ terms.
Hence it suffices to treat the case in which $\varphi$ is the character $\chi_V$ of an irreducible unitary representation $V$ of $G$.
Let $\rho_V$, $\Ind\rho_V$, and $G'$ be as in \Cref{lem.induced}; the representation $\Ind\rho_V$ has dimension $\deg h\cdot\dim V$.

Let $i>m$, and let $\gamma\in \Pi$ be an element of the class $[K_i]$.
By \Cref{lem.orbits}, the components of degree one of $h^{-1}(K_i)$ correspond to the fixed points $Hs$ of the right multiplication by $\gamma$ on $H\backslash \Pi$, and if $K'$ corresponds to $Hs$, then $s\gamma s^{-1}$ is an element of the class $[K']\subset H$, so that $\chi_V(\rho([K']))=\chi_V(\rho(s\gamma s^{-1}))$ holds.
The formula for the character $\chi_{\Ind\rho_V}$ of the induced representation is
\[\chi_{\Ind\rho_V}(\gamma)=\sum_{Hs\,:\,Hs\gamma=Hs}\chi_V\bigl(\rho(s\gamma s^{-1})\bigr),\]
so that the sum of $\chi_V(\rho([K']))$ over the components $K'$ of degree one of $h^{-1}(K_i)$ is the value of $\chi_{\Ind\rho_V}$ at $\gamma$, which we write as $\chi_{\Ind\rho_V}([K_i])$.

By \Cref{lem.induced}, the Chebotarev law for compact groups in $M$ applies to $\Ind\rho_V$, regarded as a homomorphism $\Pi\to G'$ with dense image, and to the character $\chi'$ of the tautological representation of $G'$.
It yields
\[\lim_{j\to\infty}\frac1j\sum_{m<i\leq j}\chi_{\Ind\rho_V}([K_i])=\int_{G'}\chi'(g')\,dg'.\]
The integral of the character of a representation of a compact group is the dimension of the subspace of the invariant vectors.
Since the image of $\Ind\rho_V$ is dense in $G'$, the right-hand side is therefore the multiplicity of the trivial representation in $\Ind\rho_V$, which equals $\dim V^{H}$ by Frobenius reciprocity, where $V^{H}\subset V$ denotes the subspace of the vectors fixed by $\rho(H)$.
Since $\rho(H)$ is dense in $G$, we have $\dim V^{H}=\dim V^{G}=\int_G\chi_V(g)\,dg$.
This is the assertion for $\varphi=\chi_V$.
\end{proof}

\begin{thm} \label{thm.compact}
Let $(K_i)_i$ obey the Chebotarev law for compact groups in $M$, and let $h\colon N\to M$ be a finite cover branched along a finite sublink of $\mca{K}$.
Then every compatible ordering of the components of $h^{-1}(\mca{K})$ obeys the Chebotarev law for compact groups in $N$.
\end{thm}

\begin{proof}
Let $(K'_\nu)_\nu$ be a compatible ordering, let $n\in \Z_{\geq 1}$, put $L'=\bigcup_{\nu\leq n}K'_\nu$, let $G$ be a compact Lie group whose identity component is semisimple, let $\rho\colon \pi_1(N-L')\to G$ be a homomorphism with dense image, and let $\varphi\in C(G,\C)$ be a continuous class function.
Let $m$, $Y$, and $\rho_Y$ be as in the proof of \Cref{thm.compatible}; the image of $\rho_Y$ is dense.
Put $f(K')=\varphi(\rho([K']))$ for a component $K'\not\subset L'$ and $f(K')=0$ for a component $K'\subset L'$.
The function $f$ is bounded, and by \Cref{prop.degree.one.compact} for $\rho_Y$ the mean value $\frac1j\sum_{K'\in \mca{D}(j)}f(K')$ converges to $\int_G \varphi(g)\,dg$ as $j\to\infty$, because at most $m\deg h$ components do not lie in $Y$.
Since the Chebotarev law for compact groups implies the law of \Cref{dfn.Chebotarev}, \Cref{lem.compare} \textup{(2)} applies.
Since $J(\nu)\to\infty$ holds as $\nu\to\infty$, it shows that $\frac1\nu\sum_{n<\nu'\leq \nu}\varphi(\rho([K'_{\nu'}]))$ converges to $\int_G \varphi(g)\,dg$ as $\nu\to\infty$.
\end{proof}

\Cref{thmA.compact} follows from \Cref{thm.compact}, since every norm ordering is compatible by \Cref{prop.norm.compatible}; the same holds for all the orderings of \Cref{thm.lambda}.
\Cref{lem.tower} concerns the orderings only, so that the discussion of towers in \Cref{sec.towers} applies to the Chebotarev law for compact groups without change.

\section{Image orderings and the growth condition} \label{sec.naive}

An ordering $(K'_\nu)_\nu$ of the components of $h^{-1}(\mca{K})$ is called an \emph{image ordering} if the index $i(\nu)$ of the knot $h(K'_\nu)=K_{i(\nu)}$ in the sequence $(K_i)_i$ is a non-decreasing function of $\nu$, that is, if every component takes the position of its image.
These are the orderings of \cite[Question 16 (2) (i)]{Ueki7}.
If $\deg h\geq 2$ holds and $(K_i)_i$ obeys the Chebotarev law, then they are not compatible (\Cref{prop.naive.incompatible}), and the law can fail for them (\Cref{eg.running}).
The image orderings show that the condition \textup{(L2)} cannot be omitted in \Cref{thm.lambda}.
Indeed, put $\lambda(K_i)=(1+\deg h)^{i}$.
Then $\lambda$ is a length function satisfying \textup{(L1)}, and $k\,\lambda(K_i)<\lambda(K_{i+1})$ holds for every $k\leq \deg h$, so that every ordering induced by $\lambda$ is an image ordering.
The number $\pi_\lambda(T)$ grows as a constant times $\log T$, and \textup{(L2)} fails.

\begin{prop} \label{prop.naive.incompatible}
Assume that $(K_i)_i$ obeys the Chebotarev law in $M$ and that $\deg h\geq 2$ holds.
Then no image ordering of the components of $h^{-1}(\mca{K})$ is compatible.
\end{prop}

\begin{proof}
Let $m$, $\Pi$, and $H$ be as in \Cref{sec.cover}, let $\mca{N}$ be the intersection of the conjugates of $H$ in $\Pi$, and put $Q=\Pi/\mca{N}$ and $\ol{H}=H/\mca{N}$.
By \Cref{lem.count}, the mean value of the function $\fix$ over $Q$ is $1$, and $\fix(1)=\deg h\geq 2$ holds for the identity element $1\in Q$.
Since the values of $\fix$ are non-negative integers, $\fix(q)=0$ holds for some $q\in Q$.
By the Chebotarev law in $M$ for the surjection $\Pi\to Q$, the knots $K_i$ with $i>m$ such that the image of $[K_i]$ in $Q$ is the conjugacy class of $q$ have a positive density, and by \Cref{cor.orbits.finite} every component over such a knot has degree at least two.
Let $(K'_\nu)_\nu$ be an image ordering, and let $i(\nu)$ denote the index of the knot $h(K'_\nu)$ as above.
The set $\{K'_1,\dots,K'_\nu\}$ contains every component over $K_1,\dots,K_{i(\nu)-1}$, and $\nu\leq i(\nu)\deg h$ holds.
Hence the number of the components of degree at least two among $K'_1,\dots,K'_\nu$ is at least a positive constant times $\nu$ if $\nu$ is large, and \textup{(C2)} fails.
\end{proof}

The following proposition computes the densities of the classes for an image ordering.

\begin{prop} \label{prop.naive}
Assume that $(K_i)_i$ obeys the Chebotarev law in $M$.
Let $m$, $Y$, $\rho\colon \pi_1(Y)\to G$, and $C$ be as in \Cref{prop.degree.one} \textup{(2)}, and let $Q$, $\ol{H}$, and $\ol{\rho}$ be as in the proof of that proposition.
For $q\in Q$, let $\orb(q)$ denote the number of the orbits of the right multiplication by $q$ on $\ol{H}\backslash Q$, and let $\orb_C(q)$ denote the number of the orbits $O$ such that $\ol{\rho}(sq^{k}s^{-1})\in C$ holds for $k=\#O$ and for a coset $\ol{H}s\in O$.
Let $(K'_\nu)_\nu$ be an image ordering of the components of $h^{-1}(\mca{K})$.
Then, as $\nu\to\infty$, the proportion of the indices $\nu'\leq \nu$ with $K'_{\nu'}\subset Y$ and $\rho([K'_{\nu'}])=C$ converges to
\[\frac{\sum_{q\in Q}\orb_C(q)}{\sum_{q\in Q}\orb(q)}.\]
\end{prop}

\begin{proof}
The element $sq^{k}s^{-1}$ belongs to $\ol{H}$, and the condition $\ol{\rho}(sq^{k}s^{-1})\in C$ depends neither on the choice of the coset $\ol{H}s$ in the orbit nor on the choice of $s$ in the coset.
The functions $\orb$ and $\orb_C$ are class functions on $Q$.
Let $i>m$, and let $q_i\in Q$ be an element of the image of $[K_i]$.
By \Cref{cor.orbits.finite}, the knot $K_i$ has $\orb(q_i)$ components over it, and $\orb_C(q_i)$ of them satisfy $\rho([K'])=C$.
By \eqref{eq.law.class} for the surjection $\Pi\to Q$, the numbers of these components over $K_{m+1},\dots,K_j$ are asymptotic to $j$ times the mean values of $\orb$ and of $\orb_C$ over $Q$.
The components $K'_1,\dots,K'_\nu$ are the components over $K_1,\dots,K_j$ for some $j$, up to at most $\deg h$ of them, and the assertion follows.
\end{proof}

We compare \Cref{prop.naive} with the Chebotarev law in $N$.
In an image ordering $(K'_\nu)_\nu$, the components over $K_1,\dots,K_m$ are $K'_1,\dots,K'_n$ for some $n$, so that $Y=N-\bigcup_{\nu\leq n}K'_\nu$ holds and $\rho$ is one of the homomorphisms of \Cref{dfn.Chebotarev} for the sequence $(K'_\nu)_\nu$.
Hence, if an image ordering obeys the Chebotarev law in $N$, then the limit in \Cref{prop.naive} equals $\#C/\#G$ for every choice of $m$, $\rho$, and $C$.
For the groups $Q=\Z/4\Z$ and $\ol{H}=2\Z/4\Z$ of \Cref{eg.running}, the sums over $Q$ are $6$ for the orbits, $2$ for the trivial class, and $4$ for the nontrivial class, so that the quotient is $\frac26$ and $\frac46$ for the two classes, in accordance with that example.

\begin{eg} \label{eg.naive.nonabelian}
The quotient in \Cref{prop.naive} depends only on the triple $(Q,\ol{H},\ol{\rho})$, and we evaluate it for two triples in which $Q$ is not abelian.

\textup{(1)} Let $Q=S_4$, let $\ol{H}=S_3$ be the stabilizer of a point, so that $\ol{H}\backslash Q$ is a set with four elements, and let $\ol{\rho}$ be the sign.
The class of an orbit with $k$ elements is then the sign of $q^{k}$, and the values are as follows.
\begin{center}
\begin{tabular}{c|c|c|c|c}
cycle type of $q$ & number of $q$ & sizes of the orbits & trivial class & nontrivial class\\ \hline
$1^{4}$ & $1$ & $1,1,1,1$ & $4$ & $0$\\
$2\cdot 1^{2}$ & $6$ & $2,1,1$ & $1$ & $2$\\
$2^{2}$ & $3$ & $2,2$ & $2$ & $0$\\
$3\cdot 1$ & $8$ & $3,1$ & $2$ & $0$\\
$4$ & $6$ & $4$ & $1$ & $0$
\end{tabular}
\end{center}
The sums over $Q$ are $50$ for the orbits, $38$ for the trivial class, and $12$ for the nontrivial class, so that the quotient yields the densities $\frac{19}{25}$ and $\frac{6}{25}$.

\textup{(2)} Let $Q=A_4$, let $\ol{H}$ be the subgroup of order four, and let $\ol{\rho}$ be a surjection onto $\Z/2\Z$.
Then the quotient yields the densities $\frac{7}{10}$ and $\frac{3}{10}$.

In both cases the fixed points alone are equidistributed between the two classes, in accordance with \Cref{lem.count}.
\end{eg}

\begin{thm} \label{thm.necessity}
Assume that $(K_i)_i$ obeys the Chebotarev law in $M$ and that $\deg h=2$ holds, and let $\lambda$ be a length function for $(K_i)_i$ satisfying \textup{(L1)}.
Then the following three conditions are equivalent.
\begin{enumerate}
\item Every ordering of $h^{-1}(\mca{K})$ induced by $\lambda$ obeys the Chebotarev law in $N$.
\item Some ordering of $h^{-1}(\mca{K})$ induced by $\lambda$ obeys the Chebotarev law in $N$.
\item The length function $\lambda$ satisfies \textup{(L2)}.
\end{enumerate}
The implication from \textup{(2)} to \textup{(3)} holds also if $\lambda$ does not satisfy \textup{(L1)}.
\end{thm}

\begin{proof}
The condition \textup{(3)} implies \textup{(1)} by \Cref{thm.lambda}, and \textup{(1)} implies \textup{(2)}, because orderings induced by $\lambda$ exist.
We prove that \textup{(2)} implies \textup{(3)}; this part of the proof does not use \textup{(L1)}.
Let $m$, $Y$, $\Pi$, and $H$ be as in \Cref{sec.cover}.
The subgroup $H$ has index $2$ in $\Pi$, so that it is a normal subgroup.

We first find a surjective homomorphism $\rho\colon H\to \Z/2\Z$ whose kernel is a normal subgroup of $\Pi$.
The space $Y$ is the complement of a nonempty link in the oriented closed 3-manifold $N$, so that the group $H_1(Y)$ is infinite by Poincar\'e--Lefschetz duality.
Since this group is finitely generated, it surjects onto $\Z$, and hence there is a surjective homomorphism $\rho_0\colon H\to \Z/2\Z$.
Let $a\in \Pi$ be an element that does not belong to $H$, and for a homomorphism $\sigma\colon H\to \Z/2\Z$, let $\sigma^{a}$ denote the homomorphism defined by $\sigma^{a}(x)=\sigma(axa^{-1})$ for $x\in H$.
We have $(\sigma^{a})^{a}=\sigma$, because $a^{2}$ belongs to $H$ and $\Z/2\Z$ is abelian.
Put $\rho=\rho_0$ if $\rho_0^{a}=\rho_0$ holds, and put $\rho=\rho_0+\rho_0^{a}$ if it does not.
In both cases $\rho$ is nonzero, so that it is surjective, and $\rho^{a}=\rho$ holds.
Hence the kernel of $\rho$ is stable under the conjugation by $a$ and by the elements of $H$, and it is a normal subgroup of $\Pi$.

Put $\mca{N}=\ker\rho$, $Q=\Pi/\mca{N}$, and $\ol{H}=H/\mca{N}$, and let $\ol{\rho}\colon \ol{H}\to \Z/2\Z$ denote the isomorphism induced by $\rho$.
The group $Q$ has order $4$, so that it is abelian, and the subgroup $\ol{H}$ has order $2$.
If $q\in Q$ does not belong to $\ol{H}$, then $q^{2}$ belongs to $\ol{H}$, and the class $c=\ol{\rho}(q^{2})\in \Z/2\Z$ does not depend on the choice of $q$.
Indeed, the other element of $Q$ outside $\ol{H}$ is $qu$ with the nontrivial element $u\in \ol{H}$, and $(qu)^{2}=q^{2}u^{2}=q^{2}$ holds in $Q$, because $Q$ is abelian.
Let $i>m$, and let $q_i\in Q$ denote the image of the class $[K_i]$, which is one element because $Q$ is abelian.
By \Cref{cor.orbits.finite}, if $q_i$ belongs to $\ol{H}$, then $h^{-1}(K_i)$ consists of two components of degree one, and $\rho([K'])=\ol{\rho}(q_i)$ holds for both of them.
If $q_i$ does not belong to $\ol{H}$, then $h^{-1}(K_i)$ is one component $K'$ of degree two, and $\rho([K'])=c$ holds.
By the Chebotarev law in $M$ for the surjection $\Pi\to Q$, each of the four elements of $Q$ has the density $\frac14$ in the sequence $(q_i)_{i>m}$.

For large $T\in \R$, put $r(T)=\pi_\lambda(T/2)/\pi_\lambda(T)$, and let $S(T)$ denote the set of the components in $Y$ of induced length at most $T$.
Since $\lambda(K_i)$ is a non-decreasing function of $i$, the knots $K_i$ with $\lambda(K_i)\leq T$ are $K_1,\dots,K_{\pi_\lambda(T)}$, and both $\pi_\lambda(T)$ and $\pi_\lambda(T/2)$ tend to infinity as $T\to\infty$.
The components of degree one in $S(T)$ lie over the knots $K_i$ with $\lambda(K_i)\leq T$, and each of the two elements of $\Z/2\Z$ occurs $\pi_\lambda(T)/2+o(\pi_\lambda(T))$ times as the class $\rho([K'])$ of such a component $K'$.
The components of degree two in $S(T)$ lie over the knots $K_i$ with $\lambda(K_i)\leq T/2$; they are $\pi_\lambda(T/2)/2+o(\pi_\lambda(T))$ in number, and all of them have the class $c$.
Thus the class $c+1$ occurs only among the components of degree one.
Hence the proportion of the components $K'$ with $\rho([K'])=c+1$ in $S(T)$ is $1/(2+r(T))+o(1)$ as $T\to\infty$.

Let $(K'_\nu)_\nu$ be an ordering induced by $\lambda$ that obeys the Chebotarev law in $N$.
Choose $n\in \Z_{\geq 1}$ such that $L'=\bigcup_{\nu\leq n}K'_\nu$ contains $h^{-1}(L_m)$.
The inclusion $N-L'\subset Y$ induces a surjection $\pi_1(N-L')\to H$, and by the Chebotarev law in $N$ for its composite with $\rho$, the components $K'_\nu$ with $\nu>n$ and $\rho([K'_\nu])=c+1$ have the natural density $\frac12$.
For large $T\in \R$, let $\nu(T)$ denote the number of the components of $h^{-1}(\mca{K})$ of induced length at most $T$.
The set $\{K'_1,\dots,K'_{\nu(T)}\}$ consists of these components, it differs from $S(T)$ by at most $2m$ elements, and $\nu(T)\to\infty$ holds as $T\to\infty$.
Therefore $1/(2+r(T))$ converges to $\frac12$ as $T\to\infty$, that is, $r(T)$ converges to $0$, which is the condition \textup{(L2)}.
\end{proof}

\begin{eg} \label{eg.linear}
The homomorphism $\rho$ of \Cref{eg.running} is surjective, and its kernel is a normal subgroup of $\pi_1(S^{3}-K_1)$, as required in the proof of \Cref{thm.necessity}.
For that homomorphism, the group $Q$ is $\Z/4\Z$, and $c$ is the nontrivial class, so that the proportion of the trivial class among the components of induced length at most $T$ is $1/(2+r(T))+o(1)$.
The limit of $r(T)$ is $0$ for $\lambda(K_i)=\log i$, it is $\frac12$ for $\lambda(K_i)=i$, and it is $1$ for $\lambda(K_i)=3^{i}$.
The orderings induced by the third function are the image orderings.
Each of these three functions attains each of its values once, so that the trivial class has the natural densities $\frac12$, $\frac25$, and $\frac13$, respectively, for the orderings induced by them.
Thus the density of the trivial class depends on the growth of $\lambda$, and it equals $\frac12$ only for the first function, which is the only one of the three that satisfies \textup{(L2)}.
\end{eg}

\begin{rem} \label{rem.numerical}
The three densities of \Cref{eg.linear} can be observed numerically in the example of number fields of \Cref{subsec.results}, in which the prime numbers take the place of the knots.
Let $p_1<p_2<\cdots$ denote the prime numbers other than $5$, and put $n_0=148932$, so that $p_{n_0}=1999993$ is the largest prime number less than $2\cdot 10^{6}$.
Over $p_i$, the field $\Q(\sqrt5)$ has two prime ideals of degree one if $p_i\equiv \pm1 \bmod 5$ holds and one prime ideal of degree two if $p_i\equiv \pm2 \bmod 5$ holds, and the Frobenius class of such a prime ideal in $\Q(\zeta_5)/\Q(\sqrt5)$ is trivial if and only if $p_i\equiv 1 \bmod 5$ holds.
For a function $\lambda$ of the index $i$, a prime ideal of degree $k$ over $p_i$ has the induced length $k\,\lambda(i)$.
For $\lambda(i)=\log i$, $\lambda(i)=i$, and $\lambda(i)=3^{i}$, the prime ideals of induced length at most $\lambda(n_0)$ are $149015$, $186084$, and $223339$ in number, and the proportions of the trivial class among them are $0.4991$, $0.3997$, and $0.3330$, respectively.
\end{rem}

\subsection*{Acknowledgments}
The second author has been partially supported by JSPS KAKENHI Grant Number JP23K12969.
We also wish to thank the Simons Foundation (AMS-Simons travel grant) and the RIMS Joint Research Activities for funding travels that further facilitated this collaboration and allowed the authors to have in-person research meetings. 

\subsection*{AI declaration}
The second author used Claude (Anthropic; Fable 5.1, Fable 5.2, and Opus 5.5, accessed through claude.ai between September and December 2026) in the preparation of this article, for checking references, for numerical experiments, and for drafting and revising the manuscript on the basis of the authors' arguments.
Claude Fable 5.1 pointed out that \Cref{thmA.stable} can be deduced from the Chebotarev law in $M$ by a count of the components of degree one (\Cref{prop.degree.one}).
All mathematical content has been verified by the authors, who take full responsibility for it.


{\small
\bibliographystyle{amsalpha}
\bibliography{ju_stably_chebotarev.arXiv.bbl}
}

\medskip
\noindent (N.~Gropper) Department of Mathematics, Seoul National University,
Seoul, South Korea

\noindent\textit{E-mail address}: \texttt{Nadav.Gropper@gmail.com}

\medskip
\noindent (J.~Ueki) Department of Mathematics, Ochanomizu University,
2-1-1 Otsuka, Bunkyo-ku, Tokyo 112-8610, Japan

\noindent\textit{E-mail address}: \texttt{uekijun46@gmail.com}

\medskip
\noindent (Y.~Wang) Department of Mathematics, University of Illinois Urbana-Champaign,
Urbana, USA

\noindent\textit{E-mail address}: \texttt{yiwang20@illinois.edu}
\end{document}